\documentclass[11pt,letterpaper]{amsart}
\usepackage[dvipsnames]{xcolor}
\usepackage[T1]{fontenc}
\usepackage{hyperref}
\usepackage{bm}
\hypersetup{
colorlinks = True,
linkcolor=Bittersweet,
citecolor=blue,
}
\definecolor{mycolor}{RGB}{226, 90, 104}
\definecolor{bluey}{rgb}{0.0, 0.0, 1.0}
\definecolor{greeny}{rgb}{0.0, 0.5, 0.0}
\definecolor{purpley}{rgb}{0.5, 0.0, 0.5}
\definecolor{orangey}{rgb}{1.0, 0.65, 0.0}
\definecolor{yellowy}{rgb}{1.0, 1.0, 0.0}
\definecolor{limegreeny}{rgb}{0.2, 0.8, 0.2}

\usepackage[nameinlink,capitalize, noabbrev]{cleveref}
\usepackage{multirow}
\usepackage{amsfonts,amsmath,mathrsfs,amssymb,amsthm,amscd,latexsym,amstext,amsxtra}
\usepackage{etoolbox}
\usepackage[all]{xy}
\usepackage{enumerate}
\usepackage{tabularx}
\xyoption{all}
\usepackage{srcltx} 
\usepackage[english]{babel}
\usepackage{mathtools}
\usepackage{epsfig}
\usepackage[]{epigraph}
\usepackage{xy}
\usepackage{enumerate}
\usepackage{graphicx}
\usepackage{float}
\usepackage[numbers]{natbib}

\DeclarePairedDelimiter{\floor}{\lfloor}{\rfloor}

\newtheorem{theorem}{Theorem}[section]
\newtheorem{lemma}[theorem]{Lemma}
\newtheorem{corollary}[theorem]{Corollary}
\newtheorem{prop}[theorem]{Proposition}
\newtheorem{remark}[theorem]{Remark}

\newtheorem{definition}[theorem]{Definition}

\newtheorem{example}[theorem]{Example}

\newcommand{\nc}{\newcommand}
\nc{\cH}{{\mathcal H}}
\nc{\cA}{{\mathcal A}}
\nc{\cG}{{\mathcal G}}
\nc{\cC}{{\mathcal C}}
\nc{\cD}{{\mathcal D}}
\nc{\cO}{{\mathcal O}}
\nc{\cI}{{\mathcal I}}
\nc{\cB}{{\mathcal B}}
\nc{\cY}{{\mathcal Y}}
\nc{\cK}{{\mathcal K}}
\nc{\cX}{{\mathcal X}}
\nc{\cS}{{\mathcal S}}
\nc{\cE}{{\mathcal E}}
\nc{\cF}{{\mathcal F}}
\nc{\cZ}{{\mathcal Z}}
\nc{\cQ}{{\mathcal Q}}
\nc{\cN}{{\mathcal N}}
\nc{\cP}{{\mathcal P}}
\nc{\cL}{{\mathcal L}}
\nc{\cM}{{\mathcal M}}
\nc{\cT}{{\mathcal T}}
\nc{\cW}{{\mathcal W}}
\nc{\cU}{{\mathcal U}}
\nc{\cJ}{{\mathcal J}}
\nc{\cV}{{\mathcal V}}
\nc{\cR}{{\mathcal R}}
\nc{\bH}{{\mathbb H}}
\nc{\bA}{{\mathbb A}}
\nc{\bG}{{\mathbb G}}
\nc{\bC}{{\mathbb C}}
\nc{\bO}{{\mathbb O}}
\nc{\bI}{{\mathbb I}}
\nc{\bB}{{\mathbb B}}
\nc{\bY}{{\mathbb Y}}
\nc{\bK}{{\mathbb K}}
\nc{\bX}{{\mathbb X}}
\nc{\bS}{{\mathbb S}}
\nc{\bE}{{\mathbb E}}
\nc{\bF}{{\mathbb F}}
\nc{\bZ}{{\mathbb Z}}
\nc{\bQ}{{\mathbb Q}}
\nc{\bN}{{\mathbb N}}
\nc{\bP}{{\mathbb P}}
\nc{\bL}{{\mathbb L}}
\nc{\bM}{{\mathbb M}}
\nc{\bT}{{\mathbb T}}
\nc{\bW}{{\mathbb W}}
\nc{\bU}{{\mathbb U}}
\nc{\bD}{{\mathbb D}}
\nc{\bJ}{{\mathbb J}}
\nc{\bV}{{\mathbb V}}
\nc{\bbZ}{{\mathbb Z}}
\nc{\bR}{{\mathbb R}}
\nc{\fX}{{\mathfrak X}}
\nc{\Ida}{{\mathfrak a}}
\nc{\Idb}{{\mathfrak b}}
\nc{\Idp}{{\mathfrak p}}
\nc{\Idm}{{\mathfrak m}}
\nc{\fr}{{\rightarrow}}
\nc{\co}{{\nabla}}
\nc{\ok}{{\overline{K}}}
\nc{\Aut}{{\mbox{Aut}}}
\nc{\Int}{{\mbox{Int}}}
\nc{\la}{\longrightarrow}
\nc{\elemen}{\mathcal{E}(\bR^d)}
\nc{\Spec}{\mbox{Spec}}
\nc{\Proj}{\mbox{Proj}}
\nc{\Sym}{{\mathcal{S}}ym}
\nc{\divi}{\mbox{div}}
\nc{\Divi}{\mbox{Div}}
\nc{\Gal}{\mbox{Gal}}
\nc{\Bl}{\mbox{Bl}}
\nc{\GL}{\mbox{GL}}
\nc{\PGL}{\mbox{PGL}}
\nc{\mult}{\mbox{mult}}
\nc{\Conv}{\mbox{Conv}}
\nc{\Supp}{\mbox{Supp}}
\nc{\Pic}{\mbox{Pic}}
\nc{\cu}{{\overlineline{\nabla}}}
\nc{\con}{{\nabla}}
\nc{\vol}{{\mbox{vol}}}
\nc{\logc}{c}
\nc{\Ch}{\mbox{Ch}}
\nc{\Td}{\mbox{Td}}
\title[Geometric Reciprocity for Cyclic Covers]{Geometric Reciprocity for Cyclic Covers}
\author[Yerko Torres-Nova]{Yerko Torres-Nova}
\email{yerko.torres@usm.cl}
\address{Departamento de Matem\'atica, Universidad T\'ecnica Federico Santa Mar\'ia, Valpara\'iso, Chile.}

\begin{document}
\raggedbottom

\begin{abstract}
We give a geometric interpretation of a generalization of the
classical reciprocity law for Dedekind sums. By considering
generalized Dedekind sums associated with exponential functions,
we establish a reciprocity formula in $K_0(Z)$ for cyclic covers
associated with a principal divisor on a non-singular projective
variety $Z$. As an application, we derive a reciprocity law for the
geometric genera of cyclic covers of hyperplane arrangements.
For certain cyclic covers branched along $d+2$ hyperplanes
in $\mathbb{P}^d$, we characterize the cases of geometric
genus zero and one in terms of terminal singularities.
\end{abstract}

\maketitle


\tableofcontents

\section{Introduction}

The \emph{generalized Dedekind sums} are defined by
$$
S_{\mathbf{f}}(\bm{\nu}\mid\nu_k)
:=\sum_{i=1}^{\nu_k-1}\prod_{j\neq k}
f_j\left(\frac{i\nu_j}{\nu_k}\right),
\qquad k=0,\ldots,r,
$$
where $\bm{\nu}=(\nu_0,\ldots,\nu_r)$ is a vector of
pairwise coprime positive integers and
$\mathbf{f}=(f_0,\ldots,f_r)$ is a collection of
$1$-periodic functions, absolutely continuous on $(0,1)$
with possible discontinuities only in $\mathbb{Z}$.
A classical example arises when $r=2$ and
$f_0=f_1=f_2=b_1$, where $b_1$ is the
\emph{first periodic Bernoulli function}, i.e.,
$$
b_1:\bR\longrightarrow\bR,\qquad
b_1(x)=\{x\}-1/2,
$$
and $\{x\}=x-\floor{x}$ denotes the fractional part of $x$.
In this case, we recover the classical Dedekind sums
$$
S(\nu_1,\nu_2\mid\nu_0)
:=\sum_{i=1}^{\nu_0-1}
b_1\left(\frac{i\nu_1}{\nu_0}\right)
b_1\left(\frac{i\nu_2}{\nu_0}\right).
$$
The Dedekind--Rademacher reciprocity theorem
\cite{rademacherreci,rademacheremil} asserts that
\begin{align*}
\cR_{b_1}(\bm{\nu})
:=S(\nu_1,\nu_2\mid\nu_0)
+S(\nu_0,\nu_2\mid\nu_1)
+S(\nu_1,\nu_0\mid\nu_2)=\frac{\nu_0^2+\nu_1^2+\nu_2^2}
{12\nu_0\nu_1\nu_2}-\frac14.
\end{align*}
This reciprocity law has several applications linking
arithmetic, geometry and topology
(see, for instance, \cite{2009dedekindCfbirs}). In algebraic geometry, Pommersheim \cite{pommersheim1993}
used the Todd class of toric varieties to generalize
Rademacher's reciprocity law, while
Urz\'ua \cite{urzua2010} used Dedekind sums to compute
invariants of cyclic covers of algebraic surfaces.
Numerous approaches have been developed to study its
nature and to derive generalizations in various directions
\cite{carlitz74,zagier1973}. In \cite{TORRESNOVA2026},
we studied the reciprocity phenomenon for generalized
Dedekind sums by considering the expression
$$
\cR_{\mathbf{f}}(\bm{\nu})
:=\sum_{k=0}^r
S_{\mathbf{f}}(\bm{\nu}\mid\nu_k)\Delta f_k,
$$
where $\Delta f_k=f_k(1^-)-f_k(0^+)$, and obtained an
integral reciprocity formula which recovers the
Dedekind--Rademacher reciprocity theorem as a particular
case.
\par\bigskip

In this paper, we are interested in a geometric
interpretation of this reciprocity formula.
For this purpose, we extend it to pairwise coprime
nonzero integers and consider the exponential functions
$$
f_k(x)=e^{z_k\{x\}},\qquad k=0,\ldots,r.
$$
This choice is motivated by the fact that, after replacing
the variables $z_k$ by divisor classes, $\Delta f_k=e^{z_k}-1$
can be expressed in terms of the Chern character of the
corresponding line bundle.
Let $Z$ be a non-singular projective variety of dimension
$d$ over $\mathbb{C}$ and let $D=D_0+D_1+\ldots+D_r$ be
a simple normal crossing (SNC) divisor on $Z$, with $r\geq 1$.
Assume that
$$
\sum_{k=0}^r\nu_kD_k\sim 0
$$
for some pairwise coprime nonzero integers
$\nu_0,\ldots,\nu_r$.
In Section~\ref{cyclicsec}, this relation gives rise
to a family of cyclic covers
$\pi_k:Y_k\to Z$ of degree $|\nu_k|$, for $k=0,\ldots,r$.
For each $k$, we choose a projective toroidal resolution
$g_k:X_k\to Y_k$ in the sense of Definition~\ref{toroidalres}
and set
$$
h_k:=\pi_k\circ g_k:X_k\longrightarrow Z.
$$
Notice that, after setting $z_j=-D_j$ for $j=0,\ldots,r$,
the generalized Dedekind sum of modulus $|\nu_k|$ appears
in the Chern character of $h_{k*}\mathcal O_{X_k}$.
The main purpose of this paper is to establish a
reciprocity law relating these cyclic covers. More precisely,
we prove an identity in the Grothendieck ring $K_0(Z)$
involving the direct images $h_{k*}\mathcal O_{h_k^*D_k}$.
We refer to this identity as \emph{geometric reciprocity}.
Although its formulation in terms of Chern characters
follows from the reciprocity of generalized Dedekind sums,
we give a direct proof in $K_0(Z)$ by studying the jumps
of a piecewise constant family of line bundles.
\par\bigskip

When all the components $D_k$ belong to the same very ample
linear system, we obtain a reciprocity formula involving the
direct images $h_{k*}\mathcal O_{X_k}$.
For SNC hyperplane arrangements in $\mathbb{P}^d$, this
leads to a reciprocity law for the geometric genera.
In particular, if $r=d+2$, $\nu_0<0$, and $\nu_j>0$ for
$j=1,\ldots,d+2$, we give a combinatorial interpretation
of this law in terms of lattice simplices associated with
the weighted projective space $\mathbb{P}(\nu_1,\ldots,\nu_{d+2})$. Finally, we characterize the cases of geometric genus zero and
one in terms of terminal singularities.\\

The paper is organized as follows.
Section~\ref{logchern} recalls some preliminaries on
logarithmic Chern classes and toroidal morphisms.
In Section~\ref{cyclicsec}, we construct the family of
cyclic covers and study their characteristic classes.
Section~\ref{asymptoana} is devoted to the geometric
reciprocity formula and Section~\ref{applications}
to its applications to hyperplane arrangements.\\

\begin{small}
\noindent  \textbf{Use of AI tools:}
ChatGPT (OpenAI) was used to improve the exposition,
discuss mathematical arguments and explore examples.
The author takes full responsibility for the content
of this paper.
\end{small}
\section{Preliminaries}\label{logchern}

\subsection{Logarithmic Chern classes}
 Let $Z$ be a non-singular projective variety of
 dimension $d$ over $\mathbb C$.  A \emph{simple normal crossing} (SNC) divisor
$D = \sum_{j=1}^s D_j$ is a reduced effective divisor with
 distinct non-singular components $D_j$ such that, for every $p\in Z$,
 there exist local coordinates $x_1,\ldots,x_d$ in which
$D$ is defined by $$x_1\cdots x_e=0,$$ with $e\leq d$. Denote by $\cT_Z$ the tangent sheaf of $Z$ and $\Omega_{Z} = \cT_Z^{\vee}$ the sheaf of differential forms over $Z$. For an SNC divisor $D$, denote by
$\Omega_Z(\log D)$ the \emph{sheaf of logarithmic
 differentials along $D$}, i.e., the locally free
$\cO_Z$-submodule of $\Omega_Z\otimes\cO_Z(D)$
 locally generated by
\[
\frac{dx_1}{x_1},\ldots,\frac{dx_e}{x_e},
 dx_{e+1},\ldots,dx_d
\]
 in coordinates adapted to $D_{\mathrm{red}}$. Outside the divisor, it
 coincides with $\Omega_Z$.
We also set $$\Omega_Z^p(\log D):=\bigwedge^p\Omega_Z(\log D)$$
 for $p\geq 0$, with $\Omega_Z^0(\log D)=\cO_Z$.
Let $A(Z)=\bigoplus_{e\geq0}A^e(Z)$ be the Chow ring
 of $Z$, and set $A_{\bQ}(Z)=A(Z)\otimes\bQ$. In $A(Z)$, any vector bundle
$\cE$ on $Z$ has a total Chern class
$c(\cE)=\sum_{e\geq0}c_e(\cE)$ with $c_e(\cE) \in A^e(Z)$. As usual, the Chern class of $Z$ is defined as $c(Z):=c(\cT_Z)$. The \emph{logarithmic tangent bundle} is defined as
$$\cT_Z(-\log D):=\Omega_Z(\log D)^\vee.$$
We define the \emph{logarithmic Chern class} of $(Z,D)$ as $\logc(Z,D):=c(\cT_Z(-\log D))$ with the property
$$
\logc_e(Z,D) := c_e(\cT_Z(-\log D)) =(-1)^e c_e(\Omega_Z(\log D)).
$$
The \emph{logarithmic Chern numbers} are
\[
\logc_{e_1}\cdots\logc_{e_m}
:=\int_Z\logc_{e_1}(Z,D)\cdots\logc_{e_m}(Z,D),
\qquad e_1+\cdots+e_m=d.
\]

\begin{lemma}\label{residualseq}
Let $i_j:D_j\hookrightarrow Z$ be the inclusion. We have the
\emph{residue exact sequence}
\[
0\longrightarrow\Omega_Z
\longrightarrow\Omega_Z(\log D)
\longrightarrow\bigoplus_{j=1}^s i_{j*}\cO_{D_j}
\longrightarrow0.
\]
Consequently, the total logarithmic Chern class is
$$\displaystyle
\logc(Z,D)=c(Z)\prod_{j=1}^s(1+D_j)^{-1}
$$
in $A(Z)$.
\end{lemma}
\begin{proof}
For the residue exact sequence, see
\cite[2.3]{viehwegesnault1992}.
For each component $D_j$, we have the exact sequence
\begin{equation}\label{eq:idealseq}
0\longrightarrow\cO_Z(-D_j)
\longrightarrow\cO_Z
\longrightarrow i_{j*}\cO_{D_j}
\longrightarrow0.
\end{equation}
Together with the residue exact sequence,
multiplicativity of total Chern classes gives
\[
c(\Omega_Z(\log D))
=c(\Omega_Z)\prod_{j=1}^s(1-D_j)^{-1}.
\]
The claimed formula follows from
$c_e(\cE^\vee)=(-1)^e c_e(\cE)$.\\
\end{proof}

Denote by $K_0(Z)$ the Grothendieck ring of vector bundles on $Z$.
It is generated by classes $[\cE]$, subject to
$[\cE]=[\cE']+[\cE'']$ for every exact sequence
$0\to\cE'\to\cE\to\cE''\to0$, with multiplication induced by
 tensor products. Since $Z$ is non-singular, $K_0(Z)$ is canonically
 identified with the Grothendieck group of coherent sheaves. Thus,
 the class $[\mathcal F]$ of a coherent sheaf is well-defined in $K_0(Z)$.

\begin{lemma}\label{K0residue}
In $K_0(Z)$ we have
\begin{align*}
[\Omega_Z(\log D)]
 &= [\Omega_Z]+\sum_{j=1}^s
 \bigl([\cO_Z]-[\cO_Z(-D_j)]\bigr),\\
[\cT_Z(-\log D)]
 &= [\cT_Z]+\sum_{j=1}^s
 \bigl([\cO_Z]-[\cO_Z(D_j)]\bigr).
\end{align*}
\end{lemma}
\begin{proof}
The exact sequence in (\ref{eq:idealseq})
gives $[i_{j*}\cO_{D_j}]=[\cO_Z]-[\cO_Z(-D_j)]$.
The first identity follows from \Cref{residualseq}. Taking duals
 in $K_0(Z)$ yields the second identity.\\
\end{proof}

The Chern character $\Ch:K_0(Z)\to A_{\bQ}(Z)$ is additive and
 multiplicative. The Todd class extends multiplicatively to virtual
 bundles, i.e., formal differences $[\mathcal E]-[\mathcal F]\in K_0(Z)$
of vector bundles. For any divisor $D$ on $Z$ the
line bundle $\cO_Z(D)$ satisfies
$$\operatorname{Ch}(\cO_Z(D)) = e^D
= \sum_{m=0}^{d}\frac{D^m}{m!},\quad \operatorname{Td}(\cO_Z(D)) = \frac{D}{1-e^{-D}}
= \sum_{m=0}^{d}\frac{(-1)^m B_m}{m!}D^m,$$
where we identify $D$ with $c_1(\cO_Z(D))$ and $B_m$ denotes the $m$-th Bernoulli number, with
$B_1=-1/2$. In general, for a vector bundle $\cE$, these classes have the following expansions:
\begin{align*}
\Ch(\cE)
 &=\operatorname{rank}(\cE)+c_1(\cE)
 +\frac{c_1(\cE)^2-2c_2(\cE)}{2}\\
 &\quad+\frac{c_1(\cE)^3-3c_1(\cE)c_2(\cE)+3c_3(\cE)}{6}
 +\cdots,\\
\Td(\cE)
 &=1+\frac{c_1(\cE)}{2}
 +\frac{c_1(\cE)^2+c_2(\cE)}{12}
 +\frac{c_1(\cE)c_2(\cE)}{24}+\cdots.\\
\end{align*}

\subsection{Toroidal morphisms}

Let $X$ be a normal variety and $D'$ a reduced Weil divisor
on $X$. The pair $(X,D')$ is called \emph{toroidal} if,
\'etale locally around every point, it is isomorphic to a
toric variety with its toric boundary.
In particular, a non-singular variety together with an SNC
divisor is a toroidal pair. A toroidal pair $(X,D')$ is said to be
\emph{without self-intersection} if every irreducible
component of $D'$ is normal. A morphism
$$
h:(X,D')\longrightarrow (Z,D)
$$
between toroidal pairs is called \emph{toroidal} if,
\'etale locally around every point, it is induced by a toric
morphism between the corresponding toric models. This requires a toric description of the
entire local morphism, not only monomial expressions for the
equations of the boundary divisors.

\begin{example}
Let $Z=\mathbb A^2_{\mathbb C}$, with boundary $D=\{xy=0\}$,
and let
\[
h:X=\operatorname{Bl}_0(Z)\longrightarrow Z,
\qquad D'=(h^*D)_{\mathrm{red}}.
\]
The morphism $h$ is toric, hence toroidal. In one affine chart,
it is given by
\[
h(u,v)=(u,uv),
\]
with boundary $\{uv=0\}$ and exceptional divisor $E=\{u=0\}$.
Since $h$ contracts $E$ to the origin, it is not \'etale along $E$.
The \'etale locality in the definition concerns the choice of
toric charts; it does not require $h$ itself to be \'etale.
\end{example}

\begin{lemma}\label{lematoroidal}
Let $h:(X,D')\to(Z,D)$ be a generically finite toroidal morphism
 between non-singular varieties of the same dimension with SNC boundaries. Then
\[
h^*\Omega_Z(\log D)\simeq\Omega_X(\log D').
\]
In particular, for every $p\geq0$,
\[
h^*\Omega_Z^p(\log D)\simeq\Omega_X^p(\log D').
\]
\end{lemma}
\begin{proof}
The assertion is étale local on the source and target. In toric charts,
 the sheaf of logarithmic differentials is generated by logarithmic
 differentials of characters, and the map is induced by a homomorphism
 of character lattices $M_Z\to M_X$. Since $h$ is generically finite
 and both varieties have dimension $d$, this homomorphism has finite
 cokernel. Over $\mathbb C$ its representing matrix is invertible,
 so the pullback map on logarithmic differentials is an isomorphism.
Taking exterior powers gives the last assertion.\\
\end{proof}

\begin{definition}\label{toroidalres}
Let $Z$ be a non-singular projective variety and $D$
an SNC divisor on $Z$. Let $f:Y\to Z$ be a surjective finite morphism, where $Y$ is a normal
 projective variety with rational singularities, i.e., $R^ig_*\cO_X = 0 $ for all $i>0$ for any resolution of singularities $g:X \to Y$. A
\emph{toroidal resolution of singularities} is a resolution
$g:X\to Y$ for which
\[
h=f\circ g:(X,D')\longrightarrow(Z,D)
\]
is toroidal and $D'
=(h^*D)_{\mathrm{red}}$ is SNC.
\end{definition}

\begin{corollary}\label{keyresulttor}
If $g:X\to Y$ is a toroidal resolution of singularities as above,
 then, for every $p\geq0$,
\[
h_*\Omega_X^p(\log D')
\simeq\Omega_Z^p(\log D)\otimes h_*\cO_X,
\]
and
\[
R^ih_*\Omega_X^p(\log D')=0,\qquad i>0.
\]
\end{corollary}
\begin{proof}
By \Cref{lematoroidal},
$\Omega_X^p(\log D')\simeq h^*\Omega_Z^p(\log D)$.
Since $\Omega_Z^p(\log D)$ is locally free, the projection formula
 gives
\[
R^ih_*\Omega_X^p(\log D')
\simeq\Omega_Z^p(\log D)\otimes R^ih_*\cO_X.
\]
The finiteness of $f$ and the rational singularities of $Y$ imply
\[
R^ih_*\cO_X=f_*R^ig_*\cO_X=0\quad(i>0),
\qquad h_*\cO_X=f_*\cO_Y,
\]
and the result follows.\\
\end{proof}

For a proper morphism $h:X\to Z$, the pushforward in $K$-theory is
 defined on coherent classes by
\[
h_![\mathcal F]:=\sum_{i\geq0}(-1)^i[R^ih_*\mathcal F]\in K_0(Z).
\]
This notation distinguishes the $K$-theoretic pushforward from the
 direct image sheaf $h_*\mathcal F$. Under the assumptions of \Cref{keyresulttor}, we have the following.

\begin{corollary}\label{K0torpush}
For every $p\geq0$ we have,
\[
\displaystyle
h_![\Omega_X^p(\log D')]
=[\Omega_Z^p(\log D)]\cdot[f_*\cO_Y]
\]
in $K_0(Z)$. Consequently,
\[
\chi(X,\Omega_X^p(\log D'))
=\chi\bigl(Z,\Omega_Z^p(\log D)\otimes f_*\cO_Y\bigr)
=\int_Z\Ch\bigl(\Omega_Z^p(\log D)\bigr)
\Ch(f_*\cO_Y)\Td(\cT_Z).
\]
\end{corollary}
\begin{proof}
The first identity follows from \Cref{keyresulttor} and
$h_*\cO_X=f_*\cO_Y$. Taking Euler characteristics and applying
 Hirzebruch--Riemann--Roch gives the remaining formulas.
\end{proof}
\section{Cyclic covers}
\label{cyclicsec}

In this section, we follow \cite[Sec.~3]{viehwegesnault1992}.
Consider the following fixed building data
\begin{enumerate}[$\bullet$]
\item $Z$ is a non-singular projective variety of dimension $d$
over $\bC$,
\item $D=\sum_{k=0}^r D_k$ is an SNC divisor, with $r\geq1$,
\item $\nu_0,\ldots,\nu_r$ are pairwise coprime nonzero integers with
\begin{equation}\label{eq:cyclic-divisor-relation}
\sum_{k=0}^r\nu_kD_k\sim0.
\end{equation}
\end{enumerate}

Choose a rational function $\varphi\in\bC(Z)^*$ with
$$\operatorname{div}(\varphi)=\sum_{k=0}^r\nu_kD_k.$$
For each $k=0,\ldots,r$, we construct $\pi_k:Y_k\longrightarrow Z,$
where $Y_k$ is the normalization of $Z$ in the field
$$K_k=\bC(Z)(\alpha_k),\qquad \alpha_k^{|\nu_k|}=\varphi.$$
Since the integers $\nu_j$ are pairwise coprime,
the ramification index of $\pi_k$ along $D_j$ is $|\nu_k|$
for $j\neq k$, and $1$ for $j=k$.
Let $g_k:X_k\to Y_k$ be a projective toroidal resolution of
singularities, and set
$$h_k=\pi_k\circ g_k:X_k\longrightarrow Z,
\qquad D^{(k)}=(h_k^{-1}D)_{\mathrm{red}}.$$
We call $h_k:(X_k,D^{(k)})\to(Z,D)$ a
\emph{toroidal cyclic cover} associated to the building data.
The existence of these resolutions follows from the next proposition.

\begin{prop}\label{prop:cyclic-eigensheaves}
\label{thm:cyclic-decomposition}
For every $k=0,\ldots,r$, the morphism $\pi_k$ is finite and flat
of degree $|\nu_k|$. The variety $Y_k$ has rational singularities,
and the pair $(Y_k,(\pi_k^{-1}D)_{\mathrm{red}})$ is toroidal.
In particular, this pair admits a projective toroidal resolution
$g_k:X_k\to Y_k$.
Moreover, we have the decomposition
$$\mathcal L_k:=h_{k*}\cO_{X_k}
\simeq\pi_{k*}\cO_{Y_k}
\simeq\bigoplus_{i=0}^{|\nu_k|-1}\mathcal L_{k,i},$$
where
$$\mathcal L_{k,i}:=\cO_Z\left(
\sum_{j=0}^r\left\lfloor
\frac{i\nu_j}{|\nu_k|}\right\rfloor D_j\right).$$
In particular, $\mathcal L_{k,0}=\cO_Z$, and $R^q h_{k*}\cO_{X_k}=0, q>0.$
\end{prop}

\begin{proof}
For any $j\neq k$, we have
$$
\gcd(\operatorname{ord}_{D_j}(\varphi),|\nu_k|)
=\gcd(\nu_j,|\nu_k|)=1.
$$
Hence $T^{|\nu_k|}-\varphi$ is irreducible over
$\mathbb C(Z)$ by \cite[Lm.~2.12]{ambro2016}.
The finiteness, flatness and eigensheaf decomposition
follow from \cite[Lm.~3.2]{ambro2016}, since $Z$ is
non-singular and
$$
\frac{1}{|\nu_k|}\operatorname{div}(\varphi)
=\sum_{j=0}^r\frac{\nu_j}{|\nu_k|}D_j.
$$
Moreover, by \cite[Th.~3.8]{ambro2016}, the pair
$(Y_k,(\pi_k^{-1}D)_{\mathrm{red}})$ is toroidal
and $\pi_k$ is a toroidal morphism. The pair $(Y_k,(\pi_k^{-1}D)_{\mathrm{red}})$ is toroidal
without self-intersection, by the same local argument as in
\cite[Ch. II, Lm. 1]{Kempf1973ToroidalEI}.
Hence, by \cite[Ch.II, Th. 10* and 11*]{Kempf1973ToroidalEI},
it admits a projective toroidal resolution
$g_k:X_k\to Y_k$, locally induced by toric subdivisions.
Moreover, $Y_k$ has rational singularities
\cite[Lm. 2 \& Prop. 1]{viehweg1977}.
Since $Y_k$ is normal and $g_k$ is birational, we have
$g_{k*}\cO_{X_k}=\cO_{Y_k}$. The rational singularities and the
finiteness of $\pi_k$ give
$$R^q h_{k*}\cO_{X_k}
=\pi_{k*}R^q g_{k*}\cO_{X_k}=0,\qquad q>0.$$
\end{proof}

\begin{remark}\label{rem:cyclic-boundary}
Let $h_k^*D_k$ be the pullback divisor.
The divisor exact sequence and the projection formula give
$$h_{k*}\cO_{h_k^*D_k}\simeq\mathcal L_k\otimes\cO_{D_k},
\qquad R^q h_{k*}\cO_{h_k^*D_k}=0,\quad q>0.$$
\end{remark}

\begin{theorem}\label{thm:cyclic-GRR}
For a toroidal cyclic cover $h_k:(X_k,D^{(k)})\to(Z,D)$ we have
\begin{align*}
h_{k*}\left(
\operatorname{Ch}(\Omega_{X_k}^p(\log D^{(k)}))
\operatorname{Td}(\cT_{X_k})\right)
&=\operatorname{Ch}(\Omega_Z^p(\log D))
\operatorname{Td}(\cT_Z)
\sum_{i=0}^{|\nu_k|-1}\prod_{j=0}^r
e^{-\left\{\frac{i\nu_j}{|\nu_k|}\right\}D_j},
\end{align*}
in $A^*(Z)_{\mathbb Q}$ for all $p\geq0$.
\end{theorem}

\begin{proof}
Note that \eqref{eq:cyclic-divisor-relation} gives
\begin{align*}
c_1(\mathcal L_{k,i})
&=\sum_{j=0}^r\left\lfloor
\frac{i\nu_j}{|\nu_k|}\right\rfloor D_j
=-\sum_{j=0}^r\left\{
\frac{i\nu_j}{|\nu_k|}\right\}D_j.
\end{align*}
By Proposition~\ref{prop:cyclic-eigensheaves}, we have
$$\operatorname{Ch}(\mathcal L_k)
=\sum_{i=0}^{|\nu_k|-1}\prod_{j=0}^r
e^{-\left\{\frac{i\nu_j}{|\nu_k|}\right\}D_j}.$$
Since $h_k$ is toroidal and generically finite, we have
$\Omega_{X_k}^p(\log D^{(k)})
\simeq h_k^*\Omega_Z^p(\log D)$.
Hence, by the projection formula,
$$h_{k*}\Omega_{X_k}^p(\log D^{(k)})
\simeq\Omega_Z^p(\log D)\otimes\mathcal L_k.$$
Together with the vanishing in
Proposition~\ref{prop:cyclic-eigensheaves},
this gives
$$h_{k!}[\Omega_{X_k}^p(\log D^{(k)})]
=[\Omega_Z^p(\log D)]\,[\mathcal L_k]$$
in $K_0(Z)$.
Using the Grothendieck--Riemann--Roch theorem
\cite[Ch. 14]{3264} for the morphism $h_k:X_k\to Z$, we get
\begin{align*}
&h_{k*}\left(
\operatorname{Ch}(\Omega_{X_k}^p(\log D^{(k)}))
\operatorname{Td}(\cT_{X_k})\right) = \operatorname{Ch}(\Omega_Z^p(\log D))
\operatorname{Ch}(\mathcal L_k)
\operatorname{Td}(\cT_Z)\\
&\qquad=
\operatorname{Ch}(\Omega_Z^p(\log D))
\operatorname{Td}(\cT_Z)
\sum_{i=0}^{|\nu_k|-1}\prod_{j=0}^r
e^{-\left\{\frac{i\nu_j}{|\nu_k|}\right\}D_j}.
\end{align*}
\end{proof}

\begin{remark}\label{cor:cyclic-euler}
For $p=0$, observe that the holomorphic Euler characteristic of
$\cO_{X_k}$ is independent of the chosen resolution with
$$\chi(\cO_{X_k})
=\sum_{i=0}^{|\nu_k|-1}\chi(\mathcal L_{k,i}).$$
For $p>0$, if the resolution is toroidal, we have
$$\chi(\Omega_{X_k}^p(\log D^{(k)}))
=\sum_{i=0}^{|\nu_k|-1}
\chi(\Omega_Z^p(\log D)\otimes\mathcal L_{k,i}),$$
i.e., the holomorphic Euler characteristic of each
$\Omega_{X_k}^p(\log D^{(k)})$ is independent of the chosen toroidal
resolution.
\end{remark}

\begin{example}\label{ex:cyclic-partitions}
Let $H$ be a very ample divisor on $Z$ and let
$D=D_0+\cdots+D_r$ be an SNC divisor whose components
$D_k$ belong to $|H|$.
Assume there are positive integers $\nu_1,\ldots,\nu_r$ such that
$$\nu_1+\cdots+\nu_r=n\geq2,$$
where $n,\nu_1,\ldots,\nu_r$ are pairwise coprime.
Setting $\nu_0=-n$, we obtain
$$\sum_{k=0}^r\nu_kD_k\sim0.$$
Choose sections $s\in H^0(Z,\cO_Z(nH))$ and
$s_0\in H^0(Z,\cO_Z(H))$ whose zero divisors are
$\sum_{j=1}^r\nu_jD_j$ and $D_0$, respectively.
We may take
$$\varphi=\frac{s}{s_0^n}.$$
Over $Z\setminus D_0$, the equations $t^n=s$ and
$\alpha_0^n=\varphi$ are related by $\alpha_0=t/s_0$.
In particular, they define the same extension of $\mathbb C(Z)$. Hence $Y_0$ is the normalization of
the $n$-th root covering with building line bundle $\cO_Z(H)$ and
multiplicities $\nu_1,\ldots,\nu_r$.
The same building data give the covers $Y_1,\ldots,Y_r$ of degrees
$\nu_1,\ldots,\nu_r$.
\end{example}
\section{Geometric Reciprocity}\label{asymptoana}

The \emph{generalized Dedekind sums} are defined by
$$S_{\mathbf{f}}(\bm{\nu}\mid\nu_k)
=\sum_{i=1}^{\nu_k-1}\prod_{j\neq k}
f_j\left(\frac{i\nu_j}{\nu_k}\right),
\quad k=0,\ldots,r,$$
for a vector of pairwise coprime positive integers
$\bm{\nu}=(\nu_0,\ldots,\nu_r)$ and
$\mathbf{f}=(f_0,\ldots,f_r)\in\cS_1^{r+1}$, where
$$\cS_1:=\left\{f:\bR\to\bC:
\begin{array}{c}
\text{$1$-periodic},\\
\text{discontinuities at most in $\bZ$},\\
\text{absolutely continuous on $(0,1)$}
\end{array}\right\}.$$
For $\mathbf{f}=(f_0,\ldots,f_r)$, we define
$$\Delta f_k:=f_k(1^-)-f_k(0^+),\qquad
\Delta\mathbf{f}:=
\prod_{k=0}^rf_k(1^-)-\prod_{k=0}^rf_k(0^+).$$
The \emph{reciprocity of $\mathbf{f}$} over $\bm{\nu}$
is defined as
$$\cR_{\mathbf{f}}(\bm{\nu})
:=\sum_{k=0}^r
S_{\mathbf{f}}(\bm{\nu}\mid\nu_k)\Delta f_k,$$
where we reserve the notation $\cR_f(\bm{\nu})$
for the case $\mathbf{f}=(f,\ldots,f)$.
Note that if all the functions $f_k$ are continuous,
then $\cR_{\mathbf{f}}(\bm{\nu})=0$. 
In \cite{TORRESNOVA2026}, the following reciprocity
formula was proved:
\begin{equation}\label{eq:maintheorem}
\cR_{\mathbf{f}}(\bm{\nu})
=-\Delta\mathbf{f}
+\sum_{k=0}^r\nu_k\int_0^1
f_k'(\nu_kx)\prod_{j\neq k}f_j(\nu_jx)\,dx.
\end{equation}

\begin{remark}
    Although the formula is stated there for pairwise distinct
positive integers, it extends to any vector $\bm{\nu}$
of pairwise coprime nonzero integers. In this case, we define
$$S_{\mathbf{f}}(\bm{\nu}\mid\nu_k)
:=\sum_{i=1}^{|\nu_k|-1}\prod_{j\neq k}
f_j\left(\frac{i\nu_j}{|\nu_k|}\right),$$
and, denoting $\varepsilon_k=\operatorname{sgn}(\nu_k)$,
$$\cR_{\mathbf{f}}(\bm{\nu})
:=\sum_{k=0}^r
\varepsilon_k S_{\mathbf{f}}(\bm{\nu}\mid\nu_k)\Delta f_k.$$
Then formula \eqref{eq:maintheorem} holds with
$\Delta\mathbf{f}$ replaced by
$$\Delta_{\bm{\varepsilon}}\mathbf{f}
:=\lim_{x\to 1^-}\prod_{k=0}^rf_k(\nu_kx)
-\lim_{x\to 0^+}\prod_{k=0}^rf_k(\nu_kx),$$
where $\bm{\varepsilon}=(\varepsilon_0,\ldots,\varepsilon_r)$.
By periodicity, both limits depend on $\bm{\nu}$
only through $\bm{\varepsilon}$. Indeed, at each discontinuity
$t=i/|\nu_k|$, with $1\leq i<|\nu_k|$,
the jump of the product of the functions is
$$
-\varepsilon_k\Delta f_k
\prod_{j\neq k}f_j(\nu_jt).
$$
Integrating over the intervals of continuity
and summing the jumps gives the extended
reciprocity formula.
\end{remark}

 We apply this identity to the collection of functions
$$f_k(x)=e^{z_k\{x\}},\qquad k=0,\ldots,r,$$
where $z_k$ is a complex variable. Note that $\Delta f_k=e^{z_k}-1.$

\begin{lemma}\label{keycoro}
Denote $N=|\nu_0\cdots\nu_r|$,
$$A=\sum_{k=0}^r\nu_kz_k,\qquad
z_+=\sum_{\varepsilon_k=1}z_k,\qquad
z_-=\sum_{\varepsilon_k=-1}z_k.$$
We have
$$
\cR_{\mathbf{f}}(\bm{\nu})
=e^{z_-}-e^{z_+}
+e^{z_-}(e^{A/N}-1)
\sum_{i=0}^{N-1}
\prod_{k=0}^r
e^{\varepsilon_k z_k
\left\{\frac{i|\nu_k|}{N}\right\}}.
$$
In particular, if $A=0$, then
$$\cR_{\mathbf{f}}(\bm{\nu})=e^{z_-}-e^{z_+}.$$
\end{lemma}

\begin{proof}
Since $f_k'(x)=z_kf_k(x)$ almost everywhere and
$$\Delta_{\bm{\varepsilon}}\mathbf{f}
=e^{z_+}-e^{z_-},$$
the reciprocity formula \eqref{eq:maintheorem} gives
$$\cR_{\mathbf{f}}(\bm{\nu})
=e^{z_-}-e^{z_+}
+A\int_0^1\prod_{k=0}^r e^{z_k\{\nu_kx\}}\,dx.$$
Using the identity $\{-x\}=1-\{x\}$ for $x\notin\bZ$,
we have
$$
\prod_{k=0}^r e^{z_k\{\nu_kx\}}
=e^{z_-}\prod_{k=0}^r
e^{\varepsilon_kz_k\{|\nu_k|x\}}
$$
almost everywhere. Hence,
$$\cR_{\mathbf{f}}(\bm{\nu})
=e^{z_-}-e^{z_+}
+e^{z_-}A\int_0^1
\prod_{k=0}^r
e^{\varepsilon_kz_k\{|\nu_k|x\}}\,dx.$$
For each $i=0,\ldots,N-1$ and
$x\in[i/N,(i+1)/N)$, we have
$$\{|\nu_k|x\}
=\left\{\frac{i|\nu_k|}{N}\right\}
+|\nu_k|\left(x-\frac{i}{N}\right).$$
Therefore, since $\varepsilon_k|\nu_k|=\nu_k$,
\begin{align*}
A\int_{i/N}^{(i+1)/N}
\prod_{k=0}^r e^{\varepsilon_kz_k\{|\nu_k|x\}}\,dx &=
\prod_{k=0}^r e^{\varepsilon_kz_k
\left\{\frac{i|\nu_k|}{N}\right\}}
A\int_0^{1/N}e^{Ax}\,dx\\
& =
(e^{A/N}-1)
\prod_{k=0}^r e^{\varepsilon_kz_k
\left\{\frac{i|\nu_k|}{N}\right\}}.
\end{align*}
Summing over all $i$, we obtain the desired identities.\\
\end{proof}

A direct consequence is for the homogeneous case $z_k=z$ with
$$\sum_{k=0}^r\nu_k=0.$$ In this case we denote
$$
\nu_{+}=\#\{k:\nu_k>0\},\qquad
\nu_{-}=\#\{k:\nu_k<0\},
$$
and
$$
b_{k,i}:=
\sum_{j=0}^r
\left\{\frac{i\nu_j}{|\nu_k|}\right\}
=-\sum_{j=0}^r
\left\lfloor\frac{i\nu_j}{|\nu_k|}\right\rfloor
\in\mathbb Z_{\geq 0}.
$$

\begin{corollary}\label{cor:polynomial-reciprocity}
We have
$$
\sum_{k=0}^r\varepsilon_k
\sum_{i=0}^{|\nu_k|-1}e^{zb_{k,i}}
=
\nu_{+}-\nu_{-}+\sum_{a=1}^{\nu_{-}-1}e^{az}
-\sum_{a=1}^{\nu_{+}-1}e^{az}.
$$
\end{corollary}

\begin{proof}
Setting $z_k=z$ for every $k$ in Lemma~\ref{keycoro},
since $\sum_{k=0}^r\nu_k=0$, we obtain
$$
(e^z-1)\sum_{k=0}^r\varepsilon_k
\sum_{i=1}^{|\nu_k|-1}e^{zb_{k,i}}
=e^{\nu_{-}z}-e^{\nu_{+}z}.
$$
Since the $b_{k,i}$ are nonnegative integers, this is
a polynomial identity in $e^z$. Thus, cancelling the
factor $e^z-1$ and adding $\nu_{+}-\nu_{-}$ on both sides gives
the result.\\
\end{proof}

Another direct consequence of Lemma \ref{keycoro} is obtained
by evaluating the variables $z_k$ at divisor classes,
where the exponential series truncate in degree $d$.
For a tuple of divisor classes
$\mathbf{D}=(D_0,\ldots,D_r)$ in $A^1(Z)_{\mathbb Q}$,
denote
$$S_{\mathbf{D}}(\bm{\nu}\mid\nu_k)
:=
\left.
S_{\mathbf{f}}(\bm{\nu}\mid\nu_k)
\right|_{z_j=D_j}
=
\sum_{i=1}^{|\nu_k|-1}
\prod_{j\neq k}
e^{\left\{\frac{i\nu_j}{|\nu_k|}\right\}D_j}.
$$
We also write
$$
D_+=\sum_{\varepsilon_k=1}D_k,\qquad
D_-=\sum_{\varepsilon_k=-1}D_k.
$$

\begin{corollary}\label{chernreciprocity}
Let $D_0,\ldots,D_r$ be divisors on $Z$ satisfying
$$
\sum_{k=0}^{r}\nu_kD_k=0
$$
in $A^1(Z)_{\mathbb Q}$. Then the following identity holds
in $A^*(Z)_{\mathbb Q}$:
\begin{equation}
\sum_{k=0}^{r}
\varepsilon_k S_{\mathbf{D}}(\bm{\nu}\mid\nu_k)
\left(\operatorname{Ch}(\cO_Z(D_k))-1\right)
=
\operatorname{Ch}(\cO_Z(D_-))
-\operatorname{Ch}(\cO_Z(D_+)).
\end{equation}
\end{corollary}
\qed

We now return to the building data of Section~\ref{cyclicsec}
and the associated toroidal cyclic covers
$$h_k:(X_k,D^{(k)})\longrightarrow(Z,D),
\qquad k=0,\ldots,r.$$
By Proposition~\ref{prop:cyclic-eigensheaves}, we have
$$\mathcal L_k=h_{k*}\cO_{X_k}
\simeq\bigoplus_{i=0}^{|\nu_k|-1}\mathcal L_{k,i}.$$
As in the proof of Theorem~\ref{thm:cyclic-GRR},
\begin{equation}\label{eq:dedekind-chern}
\operatorname{Ch}(\mathcal L_k)-1
=\sum_{i=1}^{|\nu_k|-1}\prod_{j\neq k}
e^{-\left\{\frac{i\nu_j}{|\nu_k|}\right\}D_j}
=S_{-\mathbf{D}}(\bm{\nu}\mid\nu_k).
\end{equation}
Consequently, the formula in Theorem~\ref{thm:cyclic-GRR}
can be rewritten as
\begin{align*}
h_{k*}\left(
\operatorname{Ch}(\Omega_{X_k}^{p}(\log D^{(k)}))
\operatorname{Td}(\cT_{X_k})
\right) =
\operatorname{Ch}(\Omega_Z^{p}(\log D))
\operatorname{Td}(\cT_Z)
\left(1+S_{-\mathbf{D}}(\bm{\nu}\mid\nu_k)\right).
\end{align*}
Applying Corollary \ref{chernreciprocity} to $-\mathbf{D}$
and using \eqref{eq:dedekind-chern}, we obtain
$$
\sum_{k=0}^r\varepsilon_k
\left(\operatorname{Ch}(\mathcal L_k)-1\right)
\left(1-e^{-D_k}\right)
=e^{-D_+}-e^{-D_-}.
$$
On the other hand, by Remark~\ref{rem:cyclic-boundary},
we have
$$h_{k*}\cO_{h_k^*D_k}
\simeq\mathcal L_k\otimes\cO_{D_k}.$$
Since $\operatorname{Ch}(\cO_{D_k})=1-e^{-D_k},$
we obtain the identity
\begin{equation}\label{eq:general-signed-chern-reciprocity}
\begin{aligned}
&\operatorname{Ch}(\cO_{D_+})
+\sum_{k=0}^r\varepsilon_k
\operatorname{Ch}(h_{k*}\cO_{h_k^*D_k}) =
\operatorname{Ch}(\cO_{D_-})
+\sum_{k=0}^r\varepsilon_k
\operatorname{Ch}(\cO_{D_k})
\end{aligned}
\end{equation}
in $A^*(Z)_{\bQ}$. In fact, this identity lifts to the following integral identity
in the Grothendieck group of $Z$.

\begin{theorem}[Geometric Reciprocity]
\label{thm:general-signed-reciprocity}
With the above notation, we have
\begin{equation}\label{eq:general-signed-reciprocity}
[\cO_{D_+}]
+\sum_{k=0}^r\varepsilon_k
[h_{k*}\cO_{h_k^*D_k}]
=
[\cO_{D_-}]
+\sum_{k=0}^r\varepsilon_k[\cO_{D_k}]
\end{equation}
in $K_0(Z)$.
\end{theorem}

\begin{proof}
For $0<t<1$, consider the piecewise constant family
of line bundles
$$
\mathcal L(t):=\mathcal O_Z\left(
\sum_{k=0}^r\lfloor t\nu_k\rfloor D_k
\right).
$$
Notice that, by (\ref{eq:cyclic-divisor-relation}), for every rational $t\in(0,1)$,
$$
\operatorname{Ch}(\mathcal L(t))
=\prod_{k=0}^r e^{\lfloor t\nu_k\rfloor D_k}
=\prod_{k=0}^r e^{-\{t\nu_k\}D_k},
$$
which is precisely the integrand appearing in the proof
of Lemma \ref{keycoro}  evaluated at each $z_k=-D_k$. Pairwise coprimality ensures that each breakpoint
$t=i/|\nu_k|$, with $1\leq i<|\nu_k|$, belongs to
exactly one index $k$. Moreover,
$$
\mathcal L(i/|\nu_k|)=\mathcal L_{k,i}.
$$
Since $\mathcal L(t)$ is piecewise constant, we denote by
$\mathcal L(t^-)$ and $\mathcal L(t^+)$ its values
immediately to the left and to the right of $t$,
respectively, whenever defined. At such a breakpoint, the divisor exact sequence gives
$$[\mathcal L(t^+)]-[\mathcal L(t^-)]
=\varepsilon_k
[\mathcal L_{k,i}\otimes\cO_{D_k}].$$
Indeed, $\mathcal L_{k,i}$ corresponds to the right-hand
value if $\varepsilon_k=1$ and to the left-hand value
if $\varepsilon_k=-1$. By \eqref{eq:cyclic-divisor-relation}, we have
$$\mathcal L(0^+)=\cO_Z(-D_-),
\qquad
\mathcal L(1^-)\simeq\cO_Z(-D_+).$$
Summing all jumps therefore gives
$$[\cO_Z(-D_+)]-[\cO_Z(-D_-)]
=\sum_{k=0}^r\varepsilon_k
\left([\mathcal L_k]-[\cO_Z]\right)
[\cO_{D_k}].$$
By Remark~\ref{rem:cyclic-boundary},
$$h_{k*}\cO_{h_k^*D_k}
\simeq\mathcal L_k\otimes\cO_{D_k}.$$
Using
$$[\cO_{D_\pm}]
=[\cO_Z]-[\cO_Z(-D_\pm)]$$
and rearranging proves
\eqref{eq:general-signed-reciprocity}.\\
\end{proof}

\begin{remark}
Corollary \ref{cor:polynomial-reciprocity} can also be recovered directly from
Theorem \ref{thm:general-signed-reciprocity}. Indeed, consider the coordinate hyperplanes
$D_0,\ldots,D_r$ in $\mathbb P^r$ and assume that
$\sum_{k=0}^r\nu_k=0$. Setting
$T=[\cO_{\mathbb P^r}(-1)]$, by Proposition \ref{prop:cyclic-eigensheaves} we have
$$
[\cL_k]=\sum_{i=0}^{|\nu_k|-1}T^{b_{k,i}}.
$$
Thus, the geometric reciprocity formula becomes
$$
(1-T)\sum_{k=0}^r\varepsilon_k
\sum_{i=1}^{|\nu_k|-1}T^{b_{k,i}}
=T^{\nu_+}-T^{\nu_-}
$$
in $K_0(\mathbb P^r)\simeq\mathbb Z[T]/((1-T)^{r+1})$.
Since $1\leq b_{k,i}\leq r-1$ for $i\neq 0$ and
$\nu_\pm\leq r$, both sides have degree at most $r$.
Hence, the identity already holds in $\mathbb Z[T]$.
Cancelling the factor $1-T$ and adding $\nu_+-\nu_-$
to both sides, we recover Corollary \ref{cor:polynomial-reciprocity} by setting $T=e^z$.
\end{remark}
\section{Applications to hyperplane arrangements}\label{applications}

In this section, we study the consequences of the previous
results for cyclic covers associated to hyperplane
arrangements. We first consider the case where all the
divisors $D_k$ belong to the same linear system $|H|$,
with $H$ a very ample divisor. We then study SNC
hyperplane arrangements with positive multiplicities
$\nu_1,\ldots,\nu_r$ satisfying
$\nu_1+\cdots+\nu_r\equiv 0\pmod n$.

\subsection{Hyperplane Sections}\label{hiperplanesec}
Let $H$ be a very ample divisor on $Z$ and
assume that $D_k\in |H|$ for every $k=0,\ldots,r$.
In this case, the relation among the divisors reduces to
$$
\sum_{k=0}^r\nu_k=0.
$$
Recall our notation,
$$
\nu_{+}=\#\{k:\nu_k>0\},\qquad
\nu_{-}=\#\{k:\nu_k<0\}.
$$

\begin{corollary}\label{cor:general-common-class-reciprocity}
In $K_0(Z)$, we have
\begin{equation}\label{eq:general-common-class-reciprocity}
\sum_{k=0}^r\varepsilon_k[\mathcal L_k]
=
(\nu_{+}-\nu_{-})[\mathcal O_Z]
+\sum_{a=1}^{\nu_{-}-1}[\mathcal O_Z(-aH)]
-\sum_{a=1}^{\nu_{+}-1}[\mathcal O_Z(-aH)].
\end{equation}
In particular, for an SNC arrangement of hyperplanes
in $\mathbb P^d$, we have
\begin{equation}\label{eq:general-hyperplane-characteristic}
\sum_{k=0}^r\varepsilon_k\chi(\mathcal O_{X_k})
=
\nu_{+}-\nu_{-}+(-1)^d
\left[
\binom{\nu_{-}-1}{d+1}-\binom{\nu_{+}-1}{d+1}
\right].
\end{equation}
\end{corollary}

\begin{proof}
Since $\sum_{k=0}^r\nu_k=0$ and $D_k\sim H$ for every $k$,
by Proposition~\ref{prop:cyclic-eigensheaves} we have
$$
\mathcal L_k\simeq
\bigoplus_{i=0}^{|\nu_k|-1}
\mathcal O_Z(-b_{k,i}H),
$$
where $b_{k,i}$ are as in
Corollary~\ref{cor:polynomial-reciprocity}.
Applying the ring homomorphism
$$
\mathbb Z[e^z]\longrightarrow K_0(Z),\qquad
e^z\longmapsto[\mathcal O_Z(-H)],
$$
to the identity in Corollary~\ref{cor:polynomial-reciprocity}
gives \eqref{eq:general-common-class-reciprocity}. For $Z=\mathbb P^d$ and $H$ the hyperplane class,
we take Euler characteristics and use
$$
\sum_{a=1}^{s-1}
\chi(\mathbb P^d,\mathcal O_{\mathbb P^d}(-a))
=
(-1)^d\binom{s-1}{d+1},
\qquad s\geq 1.
$$
The second identity follows from
$\chi(\mathcal O_{X_k})=\chi(Z,\mathcal L_k)$.
\end{proof}

\begin{corollary}\label{cor:log-cohomological-reciprocity}
Assume that $\nu_+=\nu_-$. Then there is an isomorphism
of vector bundles
$$
\bigoplus_{\nu_k>0}\mathcal L_k
\simeq
\bigoplus_{\nu_k<0}\mathcal L_k.
$$
Moreover, for every $0\leq p,j\leq d$, we have
$$
\sum_{\nu_k>0}
h^j(X_k,\Omega_{X_k}^p(\log D^{(k)}))
=
\sum_{\nu_k<0}
h^j(X_k,\Omega_{X_k}^p(\log D^{(k)})).
$$
\end{corollary}

\begin{proof}
Since $\nu_+=\nu_-$, comparing the coefficients of $e^{az}$
in Corollary~4.3 and using the decomposition of $\mathcal L_k$
above, we obtain the claimed isomorphism of vector bundles. On the other hand, by Corollary~2.6, we have
$$
h_{k*}\Omega_{X_k}^p(\log D^{(k)})
\simeq \Omega_Z^p(\log D)\otimes\mathcal L_k
$$
and
$$
R^qh_{k*}\Omega_{X_k}^p(\log D^{(k)})=0,
\qquad q>0.
$$
Consider the Leray spectral sequence
$$
E_2^{a,b}
=
H^a(Z,R^bh_{k*}\Omega_{X_k}^p(\log D^{(k)}))
\Longrightarrow
H^{a+b}(X_k,\Omega_{X_k}^p(\log D^{(k)})).
$$
Since $E_2^{a,b}=0$ for every $b>0$, the spectral
sequence degenerates at $E_2$, and hence
\begin{align*}
H^j(X_k,\Omega_{X_k}^p(\log D^{(k)}))
&\simeq H^j(Z,h_{k*}\Omega_{X_k}^p(\log D^{(k)}))\\
&\simeq H^j(Z,\Omega_Z^p(\log D)\otimes\mathcal L_k).
\end{align*}
Now, tensoring the isomorphism of vector bundles in
the statement by $\Omega_Z^p(\log D)$, we obtain
$$
\bigoplus_{\nu_k>0}
\Omega_Z^p(\log D)\otimes\mathcal L_k
\simeq
\bigoplus_{\nu_k<0}
\Omega_Z^p(\log D)\otimes\mathcal L_k.
$$
Since cohomology commutes with finite direct sums,
it follows that
$$
\bigoplus_{\nu_k>0}
H^j(X_k,\Omega_{X_k}^p(\log D^{(k)}))
\simeq
\bigoplus_{\nu_k<0}
H^j(X_k,\Omega_{X_k}^p(\log D^{(k)})).
$$
Taking dimensions gives the desired equality.\\
\end{proof}

\subsection{SNC hyperplane arrangements}\label{sncsec}

Let $D=H_1+\cdots+H_r$ be an SNC arrangement of
hyperplanes in $\mathbb P^d$ and let $H$ denote the
hyperplane class. Consider an integer $n\geq 2$ and
multiplicities $0<\nu_j<n$ such that
$\gcd(n,\nu_j)=1$ for every $j=1,\ldots,r$, satisfying
\begin{equation}\label{eq:hyperplane-multiplicities}
\nu_1+\cdots+\nu_r\equiv 0\pmod n.
\end{equation}
Since
$$
\sum_{j=1}^r\nu_jH_j
\sim \left(\sum_{j=1}^r\nu_j\right)H,
$$
the divisor $\sum_{j=1}^r\nu_jH_j$ is divisible by $n$
in $\operatorname{Pic}(\mathbb P^d)$.
For $i=0,\ldots,n-1$, denote
\begin{equation}\label{eq:ai}
a_i:=\sum_{j=1}^r
\left\{\frac{i\nu_j}{n}\right\}.
\end{equation}
Notice that, by \eqref{eq:hyperplane-multiplicities},
$a_i$ is an integer. Moreover, $a_0=0$ and, by the
coprimality assumption,
$$
1\leq a_i\leq r-1,\qquad
a_i+a_{n-i}=r,
\qquad i=1,\ldots,n-1.
$$
Since
$$
\sum_{j=1}^r\nu_jH_j\sim na_1H,
$$
we consider the normalized $n$-th root cover
$\pi:Y\to\mathbb P^d$ with building line bundle
$\mathcal O_{\mathbb P^d}(a_1H)$ and multiplicities
$\nu_1,\ldots,\nu_r$.
Let $g:X\to Y$ be a projective toroidal resolution of
singularities and set
$
h=\pi\circ g, D'=(h^{-1}D)_{\mathrm{red}}.
$
Since
$$
a_i=ia_1-\sum_{j=1}^r
\left\lfloor\frac{i\nu_j}{n}\right\rfloor,
$$
by the same argument as in Proposition \ref{prop:cyclic-eigensheaves}, we have
\begin{equation}\label{eq:app-snc-push}
h_*\mathcal O_X\simeq
\bigoplus_{i=0}^{n-1}
\mathcal O_{\mathbb P^d}(-a_iH).
\end{equation}
Moreover, $R^qh_*\mathcal O_X=0$ for $q>0$, and
$$
\chi(\mathbb P^d,\mathcal O_{\mathbb P^d}(m))
=\binom{m+d}{d},
$$
so we obtain,
\begin{equation}\label{eq:app-snc-exact}
\chi(\mathcal O_X)
=\sum_{i=0}^{n-1}\binom{d-a_i}{d}.
\end{equation}
Here and below, we use the convention
$$
\binom{m}{s}
=\frac{m(m-1)\cdots(m-s+1)}{s!},
\qquad m\in\mathbb Z,\quad s\geq 0.
$$
We now compute the holomorphic Euler characteristics of
the sheaves $\Omega_X^p(\log D')$. By Lemma \ref{K0residue} and
the Euler sequence, we have
$$
[\Omega_{\mathbb P^d}(\log D)]
=(r-1)[\mathcal O_{\mathbb P^d}]
+(d+1-r)[\mathcal O_{\mathbb P^d}(-H)]
$$
in $K_0(\mathbb P^d)$. Since the generating series of exterior 
powers is multiplicative in short exact sequences of vector 
bundles, we obtain
\begin{equation}\label{eq:app-lambda}
\sum_{p=0}^d [\Omega_{\mathbb P^d}^p(\log D)]u^p
=(1+u)^{r-1}
(1+u[\mathcal O_{\mathbb P^d}(-H)])^{d+1-r},
\end{equation}
as an identity of formal power series with coefficients
in $K_0(\mathbb P^d)$. By Corollary \ref{K0torpush} and \eqref{eq:app-snc-push}, we have
$$
\chi(\Omega_X^p(\log D'))
=
\sum_{i=0}^{n-1}
\chi\left(
\Omega_{\mathbb P^d}^p(\log D)
\otimes\mathcal O_{\mathbb P^d}(-a_iH)
\right).
$$
Expanding \eqref{eq:app-lambda}, we obtain
\begin{equation}\label{eq:app-snc-log-exact}
\chi(\Omega_X^p(\log D'))
=
\sum_{i=0}^{n-1}\sum_{q=0}^p
\binom{r-1}{p-q}
\binom{d+1-r}{q}
\binom{d-a_i-q}{d}.
\end{equation}

\begin{example}
If $r=d+1$, then, up to a projective transformation,
$D$ is the toric boundary of $\mathbb P^d$. In particular,
$$
\Omega_{\mathbb P^d}(\log D)
\simeq\mathcal O_{\mathbb P^d}^{\oplus d}.
$$
Since $1\leq a_i\leq d$ for $1\leq i<n$,
formulas \eqref{eq:app-snc-exact} and
\eqref{eq:app-snc-log-exact} give
$$
\chi(\mathcal O_X)=1,\qquad
\chi(\Omega_X^p(\log D'))=\binom{d}{p}
$$
for every $0\leq p\leq d$.
\end{example}

\subsection{Geometric genus and lattice simplices}

We first study the consequences of the reciprocity formula
for the geometric genera of cyclic covers associated with
SNC hyperplane arrangements in $\mathbb{P}^d$.

\begin{theorem}\label{pgreciprocity}
In the setting of Section \ref{hiperplanesec}, let $Z=\mathbb P^d$ and
assume that $D=\sum_{k=0}^r D_k$ is an SNC arrangement
of hyperplanes. Then, we have
$$
\sum_{k=0}^{r}\varepsilon_k p_g(X_k)
=
\binom{\nu_--1}{d+1}-\binom{\nu_+-1}{d+1}.
$$
In particular, for an arrangement of $d+3$ hyperplanes
with $\nu_0<0$, and $\nu_j>0$ for $j=1,\ldots,d+2$, we have
$$
p_g(X_0)=1+\sum_{k=1}^{d+2}p_g(X_k).
$$
\end{theorem}

\begin{proof}
Since each $\mathcal{L}_k$ is a direct sum of line bundles
on $\mathbb{P}^d$ and $R^qh_{k*}\mathcal{O}_{X_k}=0$
for $q>0$, we have
$$
H^q(X_k,\mathcal{O}_{X_k})=0,\qquad 0<q<d.
$$
Consequently,
$$
\chi(\mathcal{O}_{X_k})=1+(-1)^dp_g(X_k).
$$
Substituting this expression into the reciprocity formula
of Corollary \ref{cor:general-common-class-reciprocity} gives the first identity.
The second follows by setting $\nu_{+}=d+2$ and $\nu_-=1$.\\
\end{proof}

We now give a combinatorial interpretation of the latter
identity. Notice that each non-trivial cover $\pi_k$ is
branched along precisely $d+2$ of the $d+3$ hyperplanes.
To this end, consider the cyclic cover
$h:X\to\mathbb P^d$ of Section \ref{sncsec} with
$D=H_1+\cdots+H_{d+2}$.

\begin{lemma}\label{pgformula}
With the notation of (\ref{eq:ai}), we have
$$
p_g(X)=\#\left\{1\leq i<n:a_i=1\right\}.
$$
\end{lemma}

\begin{proof}
By (\ref{eq:app-snc-push}), the vanishing of $R^qh_*\mathcal O_X$ for $q>0$
and Serre duality, we have
$$
p_g(X)=\sum_{i=1}^{n-1}\binom{a_i-1}{d}.
$$
Since $1\leq a_i\leq d+1$, we obtain
$$
p_g(X)=\#\left\{1\leq i<n:a_i=d+1\right\}.
$$
The result follows from $a_i+a_{n-i}=d+2$.\\
\end{proof}

Assume now that $n=\nu_1+\ldots+\nu_{d+2}$, where
$n,\nu_1,\ldots,\nu_{d+2}$ are positive and pairwise coprime.
Setting $\nu_0=-n$, let $h_k:X_k\to\mathbb P^d$, $k=0,\ldots,d+2$,
be the cyclic covers associated with an arrangement of $d+3$
hyperplanes $D_0,\ldots,D_{d+2}$ in general position. Consider the weighted projective space $W=\mathbb P(\nu_1,\ldots,\nu_{d+2})$
with associated lattice
$$
N=\mathbb Z^{d+2}/\mathbb Z(\nu_1,\ldots,\nu_{d+2}).
$$
Denote by $\mathbf v_j$ the image of the $j$-th standard basis vector
in $N$ and set $\mathbf v_0=0$. For $k=0,\ldots,d+2$, let
$$
\Delta_k=\operatorname{conv}(\mathbf v_0,\ldots,
\widehat{\mathbf v_k},\ldots,\mathbf v_{d+2})\subseteq N_{\mathbb R}.
$$
In particular, $\Delta_0=\Delta_W$ is the simplex associated with $W$.

\begin{corollary}\label{pglattice}
With the above notation, we have
$$
p_g(X_k)=\#\bigl(\operatorname{Int}(\Delta_k)\cap N\bigr),
\qquad k=0,\ldots,d+2.
$$
In particular,
$$
\#\bigl(\operatorname{Int}(\Delta_W)\cap N\bigr)
=1+\sum_{k=1}^{d+2}\#\bigl(\operatorname{Int}(\Delta_k)\cap N\bigr).
$$
\end{corollary}

\begin{proof}
Fix $k$ and write a point of $\Delta_k$ other than a vertex as
$$
x=\sum_{j=0}^{d+2}\lambda_j\mathbf v_j,\qquad
\lambda_k=0,\qquad 0\leq\lambda_j<1,\qquad
\sum_{j=0}^{d+2}\lambda_j=1.
$$
By the definition of $N$, we have $x\in N$ if and only if
$\lambda_j-t\nu_j\in\mathbb Z$ for $j=1,\ldots,d+2$ and some
$t\in[0,1)$. Such a $t$ is unique since the weights are coprime.
As $\sum_{j=0}^{d+2}\nu_j=0$, the same condition holds for $j=0$.
Thus $\lambda_j=\{t\nu_j\}$ for every $j$. Since $\lambda_k=0$
and the coordinates sum to one, we have
$t=i/|\nu_k|$ for some $1\leq i<|\nu_k|$. Conversely, each such $i$ satisfying
$$
\sum_{\substack{0\leq j\leq d+2\\j\neq k}}
\left\{\frac{i\nu_j}{|\nu_k|}\right\}=1
$$
gives a lattice point of $\Delta_k$ with these barycentric coordinates.
By pairwise coprimality they are all positive for $j\neq k$.
This gives the desired bijection and also shows that the only lattice
points on the boundary of $\Delta_k$ are its vertices. For $|\nu_k|>1$, the cover $\pi_k$ is branched along the $D_j$ with
$j\neq k$. Since $\sum_{j\neq k}\nu_j=-\nu_k$, their least positive
residues modulo $|\nu_k|$ satisfy (10) and give the same fractional parts.
Thus the first identity follows from Lemma~\ref{pgformula}.
If $|\nu_k|=1$, the count is empty and $X_k$
is birational to $\mathbb P^d$, so $p_g(X_k)=0$.
The last identity follows from Theorem~\ref{pgreciprocity}.\\
\end{proof}

\begin{remark}
Since 
$$\sum_{j=1}^{d+2}(\nu_j/n)\mathbf v_j=0,$$ the origin lies in the
interior of $\Delta_W$. Subdividing $\Delta_W$ from the origin into
$\Delta_1,\ldots,\Delta_{d+2}$ also gives the last identity, as the
only lattice point of $\operatorname{Int}(\Delta_W)$ on the common
faces is the origin.
The proof via reciprocity is independent of this subdivision.
\end{remark}

The cases of geometric genus zero and one admit the following
interpretations in terms of terminal singularities.

\begin{corollary}\label{pgterminal}
We have the following.
\begin{enumerate}[(i)]
\item Under the assumptions of Lemma~\ref{pgformula}, $p_g(X)=0$ if and
only if the cyclic quotient singularity of type
$\frac{1}{n}(\nu_1,\ldots,\nu_{d+2})$ is terminal.

\item Under the assumptions of Corollary~\ref{pglattice}, let
$U_k=\{x_k\neq 0\}\subset W$ for $k=1,\ldots,d+2$.
Then $U_k$ has at most terminal singularities if and only if $p_g(X_k)=0$.
In particular, $W$ has at most terminal singularities if and only if
$p_g(X_0)=1$.
\end{enumerate}
\end{corollary}

\begin{proof}
For (i), the Reid--Tai criterion \cite[Th.~4.11]{youngreid} gives
$a_i>1$ for every $1\leq i<n$ as the condition for terminality.
Since the $a_i$ are positive integers, the assertion follows from
Lemma~\ref{pgformula}. For (ii), if $\nu_k=1$, then $U_k$ is smooth and $p_g(X_k)=0$.
Otherwise, $U_k$ is the cyclic quotient of type
$\frac{1}{\nu_k}(\nu_1,\ldots,\widehat{\nu_k},\ldots,\nu_{d+2})$.
For $1\leq i<\nu_k$, set
$$
s_{k,i}=\sum_{\substack{1\leq j\leq d+2\\j\neq k}}
\left\{\frac{i\nu_j}{\nu_k}\right\}.
$$
Since $\gcd(n,\nu_k)=1$, we have $\{s_{k,i}\}=\{in/\nu_k\}\neq 0$.
Thus, as $\nu_0=-n$,
$$
\left\{\frac{i\nu_0}{\nu_k}\right\}+s_{k,i}
=1+\lfloor s_{k,i}\rfloor.
$$
Applying Lemma \ref{pgformula} to the cover of degree $\nu_k$ gives
$p_g(X_k)=\#\{1\leq i<\nu_k : s_{k,i}<1\}$.
As $s_{k,i}$ cannot equal one, the claim follows again from the
Reid--Tai criterion. Finally, by Theorem~\ref{pgreciprocity},
$$
p_g(X_0)-1=\sum_{k=1}^{d+2}p_g(X_k),
$$
which vanishes exactly when all the charts $U_k$ have at most
terminal singularities.\\
\end{proof}

\begin{remark}
For these weights, the previous result gives a geometric interpretation of
Kasprzyk's terminality criterion \cite[Prop. 2.3]{kasprzyk2013}.
\end{remark}


\bibliographystyle{plainnat}
\bibliography{ref.bib}

\vspace{0.5cm}

\end{document}